\documentclass[11pt,a4paper]{amsart}

\usepackage[margin=1.25in,a4paper]{geometry}
\usepackage{lmodern}
\usepackage[utf8]{inputenc}
\usepackage[T1]{fontenc}

\usepackage{microtype}
\usepackage[shortlabels]{enumitem}
\usepackage{svg}

\usepackage[english]{babel}
\usepackage{mathrsfs}
\usepackage{amssymb}

\usepackage{xcolor}
\definecolor{linkcol}{RGB}{0,80,158}
\definecolor{citecol}{RGB}{46,117,120}

\usepackage[colorlinks]{hyperref}
\hypersetup{
    colorlinks=true,
    linkcolor=linkcol,
    urlcolor=linkcol,
    citecolor=citecol,
}
\usepackage[hyperpageref]{backref}
\usepackage[msc-links,alphabetic]{amsrefs}
\usepackage[capitalize,nameinlink,noabbrev]{cleveref}
\crefname{equation}{}{}
\numberwithin{equation}{section}

\theoremstyle{plain}
\newtheorem{theorem}{Theorem}[section]
\newtheorem{lemma}[theorem]{Lemma}
\newtheorem{corollary}[theorem]{Corollary}

\theoremstyle{definition}
\newtheorem*{definition}{Definition}

\theoremstyle{remark}

\newcommand{\bC}{\mathbb{C}}
\newcommand{\bD}{\mathbb{D}}

\newcommand{\bR}{\mathbb{R}}
\newcommand{\bT}{\mathbb{T}}
\newcommand{\bZ}{\mathbb{Z}}

\newcommand{\sC}{\mathscr{C}}

\newcommand{\sG}{\mathscr{G}}
\newcommand{\sH}{\mathscr{H}}

\newcommand{\sM}{\mathscr{M}}

\newcommand{\abs}[1]{\lvert#1\rvert}
\newcommand{\Abs}[1]{\left\lvert#1\right\rvert}

\newcommand{\norm}[1]{\lVert#1\rVert}

\renewcommand{\Re}{\operatorname{Re}}
\renewcommand{\Im}{\operatorname{Im}}
\newcommand{\dd}{\mathrm{d}}
\newcommand{\e}{\mathrm{e}}

\title[Essential norms of composition operators on $\sH^2$]{A note on the essential norms of composition operators on the Hardy space of Dirichlet series}

\author{Viktor Andersson}
\address{Department of Mathematical Sciences, Norwegian University of Science and Technology (NTNU), 7491 Trondheim, Norway}
\email{viktor.andersson@ntnu.no}
\date{\today}

\begin{document}
\begin{abstract}
Let $\sH^2$ denote the Hilbert space of ordinary Dirichlet series with square-summable coefficients. We show that for a symbol $\varphi$ in the Gordon--Hedenmalm class of characteristic zero, the square of the essential norm of its associated composition operator on $\sH^2$ is
$$\norm{\sC_\varphi}_\e^2=\limsup_{\Re w\,\downarrow\,\frac{1}{2}}\frac{\sM(\varphi,w)}{\Re w-1/2},$$
where $\sM(\varphi,\,\cdot\,)$ denotes the mean counting function of $\varphi$. As a corollary, we obtain also a sharp upper bound on the essential norm in terms of the value $\Re\varphi(+\infty)$.
\end{abstract}
\thanks{The author is supported by Grant 354537 of the Research Council of Norway.}
\maketitle

\section{Introduction}

The Hardy space of Dirichlet series $\sH^2$ consists of all ordinary Dirichlet series $f(s)=\sum_{n=1}^\infty a_nn^{-s}$ satisfying
$$\norm{f}_{\sH^2}^2=\sum_{n=1}^\infty\abs{a_n}^2<\infty.$$
An application of the Cauchy--Schwarz inequality shows that $\sH^2$ consists of absolutely convergent Dirichlet series in the half-plane $\bC_{1/2}$, where we write $\bC_\kappa=\{s\in\bC:\Re s>\kappa\}$.

Perhaps the most successful investigation into the operator-theoretic aspects of $\sH^2$ has been the study of its composition operators. For a function $\varphi:\bC_{1/2}\to\bC_{1/2}$, its associated composition operator is defined by
$$\sC_\varphi:f\mapsto f\circ\varphi.$$
In many ways, the space $\sH^2$ behaves similarly to the Hardy space $H^2(\bD)$ of the disk, but in many other ways, the theory is significantly more complicated in the Dirichlet series setting. For example, a classical result of Littlewood states that any analytic self-map of $\bD$ induces a bounded composition operator on $H^2(\bD)$. For $\sH^2$, the characterization is a lot more restrictive and was first determined by Gordon and Hedenmalm in their seminal paper \cite{gordon_composition_1999}. They showed that $\sC_\varphi$ is bounded on $\sH^2$ if and only if $\varphi$ belongs to the following class of functions, commonly referred to as the Gordon--Hedenmalm class.

\begin{definition}
    The \emph{Gordon--Hedenmalm class} $\sG$ consists of all functions $\varphi:\bC_{1/2}\to\bC_{1/2}$ that can be written as
    $$\varphi(s)=c_0s+\psi(s),$$
    where $c_0$ is a non-negative integer, called the \emph{characteristic} of $\varphi$, and $\psi$ is a Dirichlet series that converges uniformly on $\bC_\kappa$ for all $\kappa>0$ and that satisfies the following mapping properties:
    \begin{enumerate}[(a)]
        \item If $c_0=0$, then $\psi(\bC_0)\subseteq\bC_{1/2}$.
        \item If $c_0\geq 1$, then either $\psi(\bC_0)\subseteq\bC_0$ or $\psi(s)\equiv i\tau$ for some $\tau\in\bR$.
    \end{enumerate}
    Furthermore, $\sG_0$ and $\sG_{\geq1}$ consist of the elements of the Gordon--Hedenmalm class with zero characteristic and positive characteristic, respectively.
\end{definition}

The behavior of composition operators differs substantially between the classes $\sG_0$ and $\sG_{\geq1}$, owing in part to the fact that the linear term dominates for large values of $\Re s$ in the latter class. Indeed, for any somewhere convergent Dirichlet series $f(s)=\sum_{n=1}^\infty a_nn^{-s}$, it is the case that $f(s)$ converges to $a_1$ as $\Re s\to\infty$, and for this reason we will also write $f(+\infty)=a_1$.

The problem of characterizing compactness of composition operators on $\sH^2$ in terms of the function-theoretic properties of their symbols has been a major problem since the characterization of boundedness of Gordon and Hedenmalm. To this day, there is still no function-theoretic characterization of compactness of $\sC_\varphi$ when $\varphi\in\sG_{\geq1}$, although several partial results are known; see, for example, \cites{bayart_compact_2003,bailleul_composition_2015,bayart_hardy_2002,bayart_compact_2017,queffelec_approximation_2015,bayart_counting_2024}. For $\varphi\in\sG_0$, however, the problem was solved by Brevig and Perfekt \cite{brevig_mean_2021}*{Theorem 1.4}. To state their result, we recall that the mean counting function of $\varphi\in\sG_0$ is defined by
$$\sM(\varphi,w)=\lim_{\sigma_0\downarrow0}\lim_{T\to\infty}\frac{\pi}{T}\sum_{\substack{\varphi(s)=w \\\abs{\Im s}<T\\\Re s>\sigma_0}}(\Re s-\sigma_0)$$
for $w\in\bC_{1/2}\setminus\{\varphi(+\infty)\}$, where each term is repeated by multiplicity.\footnote{It is worth noting that the definition of the mean counting function used by Brevig and Perfekt has each term of the form $\Re s$ and not $\Re s-\sigma_0$. These two definitions are equivalent, however, by \cite{brevig_mean_2021}*{Theorem 6.4}, but this is a non-trivial fact.} The mean counting function always exists and is finite, and the role it plays for composition operators with symbols in $\sG_0$ is analogous to the role played by the Nevanlinna counting function for composition operators on $H^2(\bD)$. The result of Brevig and Perfekt can now be stated as saying that for $\varphi\in\sG_0$, the composition operator $\sC_\varphi:\sH^2\to\sH^2$ is compact if and only if
$$\lim_{\Re w\,\downarrow\,\frac{1}{2}}\frac{\sM(\varphi,w)}{\Re w-1/2}=0.$$
This should be compared with the seminal paper \cite{shapiro_essential_1987}, where Shapiro showed that an analytic function $\varphi:\bD\to\bD$ induces a compact composition operator on $H^2(\bD)$ if and only if
$$\lim_{\abs{w}\,\uparrow\,1}\frac{N(\varphi,w)}{\log\frac{1}{\abs{w}}}=0,$$
where $N(\varphi,\,\cdot\,)$ denotes the Nevanlinna counting function of $\varphi$. In fact, Shapiro also computed the square of the essential norm of the composition operator on $H^2(\bD)$ with symbol $\varphi$ as precisely
$$\limsup_{\abs{w}\,\uparrow\,1}\frac{N(\varphi,w)}{\log\frac{1}{\abs{w}}}.$$
The main result of this note shows that the expression of Brevig and Perfekt in fact also gives the square of the essential norm of composition operators on $\sH^2$ with symbol in $\sG_0$, just as in Shapiro's result for $H^2(\bD)$.

\begin{theorem}\label{theorem:essential-norm}
    If $\varphi\in\sG_0$, then
    $$\norm{\sC_\varphi}_\e^2=\limsup_{\Re w\,\downarrow\,\frac{1}{2}}\frac{\sM(\varphi,w)}{\Re w-1/2}.$$
\end{theorem}

As a consequence of this theorem we obtain also a sharp upper bound on the essential norm. To state it, write $\bT^\infty=\bT\times\bT\times\cdots$ for the infinite-dimensional torus, equipped with its normalized Haar measure $m_\infty$, and recall that to any $\varphi\in\sG_0$, we can associate generalized boundary values by
$$\varphi^*(\chi)=\lim_{\sigma\downarrow0}\varphi_\chi(\sigma)$$
for almost every $\chi\in\bT^\infty$, where $\varphi_\chi$ denotes the vertical limit function of $\varphi$ corresponding to $\chi$. For more details the reader is referred to \cite{brevig_norms_2020}*{Section 2}.

\begin{corollary}\label{corollary:essential-norm-bound}
    Let $\varphi\in\sG_0$ and set $\alpha=\Re\varphi(+\infty)-1/2$. Then
    
    $$\norm{\sC_\varphi}_\e\leq\sqrt{\frac{2}{\alpha}}$$
    with equality if and only if $\Re\varphi^*(\chi)=1/2$ for almost every $\chi\in\bT^\infty$.
\end{corollary}

This corollary should be compared with \cite{brevig_mean_2021}*{Theorem 1.2}, which provides a different characterization of when $\Re\varphi^*(\chi)=1/2$ for almost every $\chi\in\bT^\infty$, and we will use this characterization to prove the corollary. It should also be compared with a problem of Hedenmalm \cite{hedenmalm_dirichlet_2004}*{Problem 3}, which asks for upper bounds on the norm of composition operators on $\sH^2$ in terms of $\varphi(+\infty)$; the corollary gives such a bound for the essential norm. There is also an interesting parallel with $H^2(\bD)$, where Shapiro \cite{shapiro_what_2000} showed that the essential norm of a composition operator $C_\varphi:H^2(\bD)\to H^2(\bD)$ satisfies
\begin{equation}\label{eq:essential-norm-disk}
\norm{C_\varphi}_\e\leq\sqrt{\frac{1+\abs{\varphi(0)}}{1-\abs{\varphi(0)}}}
\end{equation}
with equality if and only if $\varphi$ is inner. In fact, the inequality \cref{eq:essential-norm-disk} also holds for the norm, and if $\varphi(0)\neq0$, then equality for the norm is also equivalent to $\varphi$ being inner. \cref{corollary:essential-norm-bound} should also be compared with \cite{brevig_sharp_2017}*{Corollary 3}, where Brevig shows the same sharp upper bound for the norm of $\sC_\varphi$ under additional assumptions on $\alpha$.

Our proof will follow the same general approach as used by Shapiro for $H^2(\bD)$, relying heavily on the Stanton formula for $\sH^2$ \cite{brevig_mean_2021}*{Theorem 1.3}, which tells us that if $\varphi\in\sG_0$, then
\begin{equation}\label{eq:stanton}
    \norm{\sC_\varphi f}_{\sH^2}^2=\abs{f(\varphi(+\infty))}^2+\frac{2}{\pi}\iint\limits_{\bC_{1/2}}\abs{f'(w)}^2\sM(\varphi,w)\,\dd A(w),
\end{equation}
where $A$ denotes two-dimensional Lebesgue measure. This immediately highlights the main difficulty for $\sH^2$ that is not present in the disk. If $f$ is a Dirichlet polynomial, then we may equivalently compute its norm by
$$\norm{f}_{\sH^2}^2=\lim_{T\to\infty}\frac{1}{2T}\int_{-T}^T\abs{f(it)}^2\,\dd t,$$
and so the norm on $\sH^2$ naturally appears as a vertical average as opposed to simply an integral over the boundary as in the disk setting, which provides a layer of difficulty when applying the Stanton formula. The way we deal with this difficulty is through embedding functions in $\sH^2$ into certain weighted $L^2$-spaces on the vertical line $\Re s=1/2$ (\cref{lemma:large-T-estimate,lemma:embedding-inequality} below).

\section{Proofs of \texorpdfstring{\cref{theorem:essential-norm}}{Theorem~\ref{theorem:essential-norm}} and \texorpdfstring{\cref{corollary:essential-norm-bound}}{Corollary~\ref{corollary:essential-norm-bound}}}

As mentioned in the introduction, we shall take the same general approach used by Shapiro \cite{shapiro_essential_1987} to compute the essential norm of composition operators on $H^2(\mathbb D)$. For the upper bound we shall work with the operators $T_N:\sH^2\to\sH^2$ defined by
$$T_Nf(s)=\sum_{n=N+1}^\infty a_nn^{-s}$$
for $f(s)=\sum_{n=1}^\infty a_nn^{-s}$ in $\sH^2$. That is, the operators $T_N$ give us the tails of our series, and we may equivalently write $T_N=I-S_N$, where $S_N$ is the $N$th partial sum operator. It is also worth noting that $T_N$ is an orthogonal projection, and so $\norm{T_N}=1$. The first thing we need is a pointwise estimate for the tail and its derivative.

\begin{lemma}\label{lemma:tail-bound}
    For all positive integers $N$, all $f\in\sH^2$, and all $s\in\bC_{1/2}$, it holds that
    $$\abs{T_Nf(s)}^2\leq\frac{1}{(2\Re s-1)N^{2\Re s-1}}\norm{T_Nf}_{\sH^2}^2.$$
    Furthermore, for all integers $N\geq8$, all $f\in\sH^2$, and all $s\in\bC_{1/2}$, it holds that
    $$\abs{(T_Nf)'(s)}^2\leq\frac{4(\Re s)^2+1}{(2\Re s-1)^3}\frac{\log^2 N}{N^{2\Re s-1}}\norm{T_Nf}_{\sH^2}^2.$$
\end{lemma}

\begin{proof}
    The first estimate follows from the Cauchy--Schwarz inequality together with the estimate
    $$\sum_{n=N+1}^\infty n^{-2\Re s}\leq\int_N^\infty\frac{\dd t}{t^{2\Re s}}=\frac{1}{(2\Re s-1)N^{2\Re s-1}}.$$
    For the second estimate, observe that if $\Re s>1/2$, then $t\mapsto(\log^2t)t^{-2\Re s}$ is decreasing for $t\geq e^2=7.389...$, so we can estimate
    \begin{align*}
    \sum_{n=N+1}^\infty(\log^2n)n^{-2\Re s}
        &\leq\int_N^\infty\frac{\log^2 t}{t^{2\Re s}}\,\dd t \\
        &=\frac{1}{N^{2\Re s-1}}\left(\frac{\log^2 N}{2\Re s-1}+\frac{2\log N}{(2\Re s-1)^2}+\frac{2}{(2\Re s-1)^3}\right) \\
        &\leq\frac{4(\Re s)^2+1}{(2\Re s-1)^3}\frac{\log^2N}{N^{2\Re s-1}}.
    \end{align*}
    From here, the result follows by an application of Cauchy--Schwarz.
\end{proof}

Let $H_\kappa f(s)=f(s+\kappa)$ denote horizontal translation by $\kappa>0$, and recall that if $f\in\sH^2$, then $H_\kappa f'\in\sH^2$ for all $\kappa>0$. We will also need the following simple lemma relating the norm of $f$ to that of the horizontal translations of its derivative. This can be seen as a version of the Littlewood--Paley formula for $\sH^2$; compare with \cite{bayart_approximation_2016}*{Theorem 5.1} and \cite{andersson_littlewood-paley_2026}*{Theorem 1.1}.

\begin{lemma}\label{lemma:norm-horizontal-translations}
    If $f\in\sH^2$, then
    $$\norm{f}_{\sH^2}^2=\abs{f(+\infty)}^2+4\int_0^\infty\norm{H_\sigma f'}_{\sH^2}^2\sigma\,\dd\sigma.$$
\end{lemma}

\begin{proof}
    Take $f(s)=\sum_{n=1}^\infty a_nn^{-s}$ in $\sH^2$ and note that
    $$H_\sigma f'(s)=-\sum_{n=1}^\infty\log(n)a_nn^{-\sigma}n^{-s},$$
    so that
    $$\int_0^\infty\norm{H_\sigma f'}_{\sH^2}^2\sigma\,\dd\sigma=\sum_{n=2}^\infty\log^2(n)\abs{a_n}^2\int_0^\infty n^{-2\sigma}\sigma\,\dd\sigma=\frac{1}{4}\sum_{n=2}^\infty\abs{a_n}^2.$$
    From here the result readily follows.
\end{proof}

The last things we need to prove the upper bound in \cref{theorem:essential-norm} are some lemmas that let us deal with the Stanton formula, which gives us an integral over $\bC_{1/2}$ where we can no longer simply estimate and apply the Littlewood--Paley formula as in Shapiro's proof. The first such lemma is an inequality that will allow us to reduce our consideration to a horizontal half-strip in place of the whole half-plane $\mathbb C_{1/2}$. This inequality is a trivial modification of \cite{brevig_mean_2021}*{Lemma 7.2}, and the proof is the same; we therefore leave the details to the reader.

\begin{lemma}\label{lemma:large-T-estimate}
    Let $\omega:[0,\infty)\to[0,\infty)$ be decreasing and in $L^1\cap L^\infty$. Then
    $$\int_T^\infty\abs{f(1/2+it)}^2\omega(t)\,\dd t\leq C\left(\norm{\omega}_{L^\infty([T,\infty))}+\norm{\omega}_{L^1([T,\infty))}\right)\norm{f}_{\sH^2}^2$$
    for all $f\in\sH^2$ and all $T>0$, where $C>0$ is an absolute constant.
\end{lemma}

The next lemma is a Hilbert-type inequality concerning $L^2$-embeddings on the line $\Re s=1/2$ when weighted against a Poisson kernel of the right half-plane. The inequality is very similar to the Hilbert-type inequalities considered by Brevig in \cite{brevig_sharp_2017} and indeed arises from the same family of bilinear forms as considered there. Where our result differs is that we estimate the diagonal in this bilinear form separately, leading to a term $1/n$ that we will need later. The lemma should also be compared with \cite{brevig_spectrum_2024}.

\begin{lemma}\label{lemma:embedding-inequality}
    For all $f(s)=\sum_{n=1}^\infty a_nn^{-s}$ in $\sH^2$ and all $\sigma>0$, it holds that
    $$\frac{1}{\pi}\int_\bR\abs{f(1/2+it)}^2\frac{\sigma}{\sigma^2+t^2}\,\dd t\leq\sum_{n=1}^\infty\left(\frac{1}{n}+\frac{2}{\sigma}\right)\abs{a_n}^2.$$
\end{lemma}

\begin{proof}
    Expanding the square and using that
    $$I_\sigma(x)=\frac{1}{\pi}\int_\bR x^{it}\frac{\sigma}{\sigma^2+t^2}\,\dd t=\left(\frac{1}{\max\{x,1/x\}}\right)^\sigma,$$
    we can compute
    $$\frac{1}{\pi}\int_\bR\abs{f(1/2+it)}^2\frac{\sigma}{\sigma^2+t^2}\,\dd t=\sum_{n,m=1}^\infty \frac{a_n\overline{a_m}}{\sqrt{nm}}I_\sigma(m/n)=\sum_{n,m=1}^\infty a_n\overline{a_m}\frac{(nm)^{\sigma-1/2}}{(\max\{n,m\})^{2\sigma}}.$$
    The diagonal of this last sum corresponds to the first term we want, and so we only need to estimate the off-diagonal. For this, we apply Cauchy--Schwarz to estimate
    $$\sum_{\substack{n,m\geq1\\n\neq m}} a_n\overline{a_m}\frac{(nm)^{\sigma-1/2}}{(\max\{n,m\})^{2\sigma}}\leq\sum_{n=1}^\infty\abs{a_n}^2\sum_{\substack{m\geq1\\n\neq m}}\frac{1}{m}\left(\frac{nm}{(\max\{n,m\})^2}\right)^\sigma.$$
    The result now readily follows, since
    \begin{multline*}
    \sum_{\substack{m\geq1\\n\neq m}}\frac{1}{m}\left(\frac{nm}{(\max\{n,m\})^2}\right)^\sigma
        =\sum_{m=1}^{n-1}\frac{1}{m}\left(\frac{m}{n}\right)^\sigma+\sum_{m=n+1}^\infty\frac{1}{m}\left(\frac{n}{m}\right)^\sigma \\
        \leq n^{-\sigma}\int_0^n x^{\sigma-1}\,\dd x+n^\sigma\int_n^\infty\frac{\dd x}{x^{\sigma+1}}
        =\frac{2}{\sigma}.
    \end{multline*}
\end{proof}

With this we can prove the last remaining lemma.

\begin{lemma}\label{lemma:limsup-bound-by-one}
    If $T>0$ and $\delta>0$, then
    $$\frac{2}{\pi}\int_0^\delta\int_{-T}^T\abs{f'\left(1/2+\sigma+it\right)}^2\sigma\,\dd t\,\dd\sigma\leq(1+\delta)(1+\delta^2T^2)\norm{f}_{\sH^2}^2$$
    for all $f\in\sH^2$.
\end{lemma}

\begin{proof}
    Fix $T,\delta>0$ and $f(s)=\sum_{n=1}^\infty a_nn^{-s}$ in $\sH^2$. Start by estimating
    \begin{align*}
    \frac{1}{\pi}\int_{-T}^T\abs{f'\left(1/2+\sigma+it\right)}^2\,\dd t
        &\leq\frac{(1/\delta)^2+T^2}{1/\delta}\frac{1}{\pi}\int_{-T}^T\abs{f'\left(1/2+\sigma+it\right)}^2\frac{1/\delta}{(1/\delta)^2+t^2}\,\dd t \\
        &\leq\frac{1+\delta^2T^2}{\delta}\frac{1}{\pi}\int_\bR\abs{f'(1/2+\sigma+it)}^2\frac{1/\delta}{(1/\delta)^2+t^2}\,\dd t.
    \end{align*}
    Since $H_\sigma f'\in\sH^2$ for all $\sigma>0$, we can apply \cref{lemma:embedding-inequality} to the above to estimate
    \begin{align*}
    \frac{1}{\pi}\int_{-T}^T\abs{f'\left(1/2+\sigma+it\right)}^2\,\dd t
        &\leq\frac{1+\delta^2T^2}{\delta}\sum_{n=2}^\infty\left(\frac{1}{n}+2\delta\right)\abs{a_n}^2(\log^2n)n^{-2\sigma} \\
        &\leq(1+\delta^2T^2)\left(\frac{1}{\delta}\norm{f}_{\sH^2}^2+2\norm{H_\sigma f'}_{\sH^2}^2\right),
    \end{align*}
    where the second inequality simply follows from estimating $(\log^2n)n^{-2\sigma-1}\leq 1$ and then using the definition of the norm. From here, the result follows by multiplying both sides by $2\sigma$, integrating in $\sigma$ over $(0,\delta)$, and using \cref{lemma:norm-horizontal-translations} to estimate the last term.
\end{proof}

With these lemmas taken care of, we can now prove \cref{theorem:essential-norm}.

\begin{proof}[Proof of \cref{theorem:essential-norm}]
    We start by proving the upper bound. Begin by recalling that $T_N=I-S_N$, where $S_N$ is the $N$th partial sum operator. As $S_N$ is compact and self-adjoint for all $N$, as $\norm{T_N}=1$ for all $N$, and as $\norm{T_Nf}_{\sH^2}\to0$ as $N\to\infty$ for all $f\in\sH^2$, we have by \cite{shapiro_essential_1987}*{Proposition 5.1} that
    $$\norm{\sC_\varphi}_\e^2=\lim_{N\to\infty}\norm{\sC_\varphi T_N}^2.$$
    Fix $f\in\sH^2$ with $\norm{f}_{\sH^2}\leq1$ and an integer $N\geq8$. Using the Stanton formula \cref{eq:stanton}, we can compute
    $$\norm{\sC_\varphi T_Nf}_{\sH^2}^2=\abs{T_N f(\varphi(+\infty))}^2+\frac{2}{\pi}\iint\limits_{\bC_{1/2}}\abs{(T_Nf)'(w)}^2\sM(\varphi,w)\,\dd A(w).$$
    Let $\delta>0$, split the above integral into one over $\bC_{1/2+\delta}$ and one over its complement, and use the bounds in \cref{lemma:tail-bound} to estimate
    \begin{multline*}
    \norm{\sC_\varphi T_Nf}_{\sH^2}^2
        \leq\frac{1}{(2\Re\varphi(+\infty)-1)N^{2\Re{\varphi(+\infty)-1}}}
        +C_\delta\iint\limits_{\bC_{1/2+\delta}}\frac{\sM(\varphi,w)}{N^{2\Re w-1-\delta}}\,\dd A(w) \\
        +\frac{2}{\pi}\iint\limits_{\bC_{1/2}\setminus\bC_{1/2+\delta}}\abs{(T_Nf)'(w)}^2\sM(\varphi,w)\,\dd A(w)
    \end{multline*}
    for some $C_\delta>0$. Next, it is clear that if we take a supremum over all such $f$ in the above, then we may replace $T_Nf$ with $f$. Furthermore, if we let $N\to\infty$, then the first two terms both vanish. Consequently, by taking the supremum and then letting $N\to\infty$, we obtain that
    \begin{equation}\label{eq:ess-norm-bound}
        \norm{\sC_\varphi}_\e^2\leq\sup_{\substack{f\in\sH^2\\\norm{f}_{\sH^2}\leq1}}\frac{2}{\pi}\iint\limits_{\bC_{1/2}\setminus\bC_{1/2+\delta}}\abs{f'(w)}^2\sM(\varphi,w)\,\dd A(w)
    \end{equation}
    for all $\delta>0$. Set
    $$L=\limsup_{\Re w\,\downarrow\,\frac{1}{2}}\frac{\sM(\varphi,w)}{\Re w-1/2},$$
    let $\varepsilon>0$, and choose $\delta_0>0$ such that
    \begin{equation}\label{eq:mean-counting-L}
        \sM(\varphi,w)\leq(L+\varepsilon)\left(\Re w-\frac{1}{2}\right)
    \end{equation}
    whenever $1/2<\Re w\leq 1/2+\delta_0$. Next, by \cite{brevig_mean_2021}*{Theorem 1.1 and Lemma 2.3}, there exists some $C>0$ such that
    $$\sM(\varphi,\sigma+it)\leq \frac{C}{t^2}\left(\sigma-\frac{1}{2}\right)$$
    for all sufficiently large $\abs{t}$ and all $\sigma>1/2$, and so we can use \cref{lemma:large-T-estimate} to find a $T>0$ such that
    $$\int_T^\infty\abs{f'(\sigma\pm it)}^2\sM(\varphi,\sigma\pm it)\,\dd t\leq
    \varepsilon\pi\left(\sigma-\frac{1}{2}\right)\norm{H_{\sigma-1/2}f'}_{\sH^2}^2$$
    for all $f\in\mathscr H^2$ and all $\sigma>1/2$. Integrating in $\sigma$ and using this together with \cref{lemma:norm-horizontal-translations}, we get
    $$\frac{2}{\pi}\iint\limits_{\substack{\Re w>1/2 \\ \abs{\Im w}>T}}\abs{f'(w)}^2\sM(\varphi,w)\,\dd A(w)\leq4\varepsilon\int_0^\infty\norm{H_\sigma f'}_{\sH^2}^2\sigma\,\dd \sigma\leq\varepsilon\norm{f}_{\sH^2}^2$$
    for all $f\in\sH^2$. Combining this and \cref{eq:mean-counting-L} with \cref{eq:ess-norm-bound} and using \cref{lemma:limsup-bound-by-one}, we estimate
    \begin{multline*}
    \norm{\sC_\varphi}_\e^2
        \leq(L+\varepsilon)\sup_{\substack{f\in\sH^2\\\norm{f}_{\sH^2}\leq1}}\frac{2}{\pi}\int_{1/2}^{1/2+\delta}\int_{-T}^T\abs{f'(\sigma+it)}^2\left(\sigma-\frac{1}{2}\right)\,\dd t\,\dd\sigma+\varepsilon \\
        \leq(L+\varepsilon)(1+\delta)(1+\delta^2T^2)+\varepsilon
    \end{multline*}
    for all $0<\delta\leq\delta_0$. Letting $\delta\downarrow0$ and using that $\varepsilon>0$ was arbitrary, we finally obtain the desired upper bound
    $$\norm{\sC_\varphi}_\e^2\leq\limsup_{\Re w\,\downarrow\,\frac{1}{2}}\frac{\sM(\varphi,w)}{\Re w-1/2}.$$

    We now turn to proving the lower bound. Consider the family of normalized reproducing kernels
    $$f_w(s)=\frac{\zeta(s+\overline w)}{\sqrt{\zeta(2\Re w)}}$$
    for $s,w\in\bC_{1/2}$, and note that this family converges weakly to $0$ in $\sH^2$ as $\Re w\downarrow\frac{1}{2}$. For any compact operator $K$ on $\sH^2$, it is thus the case that $\norm{Kf_w}_{\sH^2}\to0$ as $\Re w\downarrow\frac{1}{2}$, and consequently we can estimate
    \begin{multline*}
    \norm{\sC_\varphi-K}_{\sH^2\to\sH^2}\geq\limsup_{\Re w\,\downarrow\,\frac{1}{2}}\norm{(\sC_\varphi-K)f_w}_{\sH^2} \\
        \geq\limsup_{\Re w\,\downarrow\,\frac{1}{2}}(\norm{\sC_\varphi f_w}_{\sH^2}-\norm{Kf_w}_{\sH^2})=\limsup_{\Re w\,\downarrow\,\frac{1}{2}}\norm{\sC_\varphi f_w}_{\sH^2}.
    \end{multline*}
    Taking an infimum over all compact operators on $\sH^2$ and again using the Stanton formula \cref{eq:stanton}, it follows that
    $$\norm{\sC_\varphi}_\e^2\geq\limsup_{\Re w\,\downarrow\,\frac{1}{2}}\norm{\sC_\varphi f_w}_{\sH^2}^2=\limsup_{\Re w\,\downarrow\,\frac{1}{2}}\frac{2}{\pi}\iint\limits_{\bC_{1/2}}\abs{f'_w(s)}^2\sM(\varphi,s)\,\dd A(s),$$
    where we have used that $f_w(\varphi(+\infty))\to0$ as $\Re w\downarrow\frac{1}{2}$. For $w\in\bC_{1/2}$, consider the biholomorphic map $\psi_w:\bD\to\bC_{1/2}$ given by
    $$\psi_w(z)=\frac{1}{2}+i\Im w+\left(\Re w-\frac{1}{2}\right)\frac{1+z}{1-z}.$$
    Note that $\psi_w(0)=w$ and that
    $$\psi_w'(z)=\frac{2\Re w-1}{(1-z)^2}.$$
    Performing the change of variables $s=\psi_w(z)$, we can write
    \begin{equation}\label{eq:appearance-of-F}
        \frac{2}{\pi}\iint\limits_{\bC_{1/2}}\abs{f'_w(s)}^2\sM(\varphi,s)\,\dd A(s)=\iint\limits_\bD F(z,w)\sM(\varphi,\psi_w(z))\,\dd A(z)
    \end{equation}
    where
    $$F(z,w)=\frac{2}{\pi}\frac{(2\Re w-1)^2}{\abs{1-z}^4}\frac{\abs{\zeta'(\psi_w(z)+\overline w)}^2}{\zeta(2\Re w)}.$$
    Write now
    $$\zeta(s)=\frac{1}{s-1}+E(s)$$
    for an entire function $E$, and observe that
    $$\psi_w(z)+\overline w=1+\frac{2\Re w-1}{1-z},$$
    so that we can write
    $$F(z,w)=\frac{1}{2\pi\zeta(2\Re w)(\Re w-1/2)^2}\Abs{1-\left(\frac{2\Re w-1}{1-z}\right)^2E'\left(1+\frac{2\Re w-1}{1-z}\right)}^2.$$
    Next, fix $0<r<1$ and note that
    $$\sup_{\abs{z}<r}\Abs{\left(\frac{2\Re w-1}{1-z}\right)^2E'\left(1+\frac{2\Re w-1}{1-z}\right)}\leq\max_{\abs{s-1}\leq\frac{1}{1-r}}\abs{E'(s)}\left(\frac{2\Re w-1}{1-r}\right)^2\to0$$
    as $\Re w\downarrow\frac{1}{2}$ and that
    $$\zeta(2\Re w)(\Re w-1/2)\to\frac{1}{2}$$
    as $\Re w\downarrow\frac{1}{2}$. Let $\varepsilon>0$ and use this to find a $\delta>0$ such that
    $$F(z,w)\geq\frac{1-\varepsilon}{\pi(\Re w-1/2)}$$
    whenever $1/2<\Re w<1/2+\delta$ and $\abs{z}<r$. Estimating the integral on the right-hand side of \cref{eq:appearance-of-F} from below by the same integral over the smaller disk $r\bD$ and using the above estimate, we then have that
    $$\frac{2}{\pi}\iint\limits_{\bC_{1/2}}\abs{f'_w(s)}^2\sM(\varphi,s)\,\dd A(s)\geq\frac{1-\varepsilon}{\pi(\Re w-1/2)}\iint\limits_{r\bD}\sM(\varphi,\psi_w(z))\,\dd A(z)$$
    whenever $1/2<\Re w<1/2+\delta$. Next, a simple modification of the proof of \cite{brevig_mean_2021}*{Lemma 6.5} shows that $\sM(\varphi,\psi_w)$ satisfies a submean value inequality on any open disk in $\bD$ where $\psi_w$ is bounded away from $\varphi(+\infty)$, which in particular is the case on $r\bD$ whenever $\Re w$ is sufficiently close to $1/2$, so that
    $$\frac{2}{\pi}\iint\limits_{\bC_{1/2}}\abs{f'_w(s)}^2\sM(\varphi,s)\,\dd A(s)\geq\frac{r^2(1-\varepsilon)}{(\Re w-1/2)}\sM(\varphi,w)$$
    for all $\Re w>1/2$ sufficiently close to $1/2$, where we have used that $\psi_w(0)=w$. Letting $\Re w\downarrow\frac{1}{2}$, then using that $0<r<1$ and $\varepsilon>0$ were arbitrary, it follows finally that
    $$\norm{\sC_\varphi}_\e^2\geq\limsup_{\Re w\,\downarrow\,\frac{1}{2}}\frac{\sM(\varphi,w)}{\Re w-1/2}.$$
    Combining this with the previously shown upper bound, the result follows.
\end{proof}

\begin{proof}[Proof of \cref{corollary:essential-norm-bound}]
    For the upper bound, use \cite{brevig_mean_2021}*{Theorem 1.1 and Lemma 2.3} to estimate
    \begin{multline}\label{eq:mean-counting-estimate}
    \frac{\sM(\varphi,w)}{\Re w-1/2}
        \leq\frac{1}{\Re w-1/2}\log\Abs{\frac{\overline w+\varphi(+\infty)-1}{w-\varphi(+\infty)}} \\
        \leq2\frac{\Re\varphi(+\infty)-1/2}{\abs{\varphi(+\infty)-w}^2}
        \leq2\frac{\Re\varphi(+\infty)-1/2}{(\Re \varphi(+\infty)-\Re w)^2}
    \end{multline}
    whenever $1/2<\Re w<\Re\varphi(+\infty)$. Consequently, \cref{theorem:essential-norm} gives
    $$\norm{\sC_\varphi}_\e^2=\limsup_{\Re w\,\downarrow\,\frac{1}{2}}\frac{\sM(\varphi,w)}{\Re w-1/2}\leq2\limsup_{\Re w\,\downarrow\,\frac{1}{2}}\frac{\Re\varphi(+\infty)-1/2}{(\Re \varphi(+\infty)-\Re w)^2}=\frac{2}{\alpha}.$$
    
    Let us now deal with the case of equality. Suppose first that $\Re\varphi^*(\chi)=1/2$ for almost every $\chi\in\bT^\infty$. By \cite{brevig_mean_2021}*{Theorem 1.2}, it then follows that
    $$\sM(\varphi,w)=\log\Abs{\frac{\overline w+\varphi(+\infty)-1}{w-\varphi(+\infty)}}$$
    for all $w\in\bC_{1/2}\setminus\{\varphi(+\infty)\}$ outside a set of zero logarithmic capacity. As any line segment has positive logarithmic capacity, we can find a sequence $\{w_n\}_{n\in\bZ^+}$ in $\bC_{1/2}$, with $\Re w_n\to1/2$ as $n\to\infty$ and $\Im w_n=\Im\varphi(+\infty)$ for all $n\in\bZ^+$, where the above equality holds. Consequently, using this together with the lower bound in \cite{brevig_mean_2021}*{Lemma 2.3}, we get that
    \begin{multline*}
    \frac{2}{\alpha}\geq\norm{\sC_\varphi}_\e^2
        =\limsup_{\Re w\,\downarrow\,\frac{1}{2}}\frac{\sM(\varphi,w)}{\Re w-1/2}
        \geq\lim_{n\to\infty}\frac{1}{\Re w_n-1/2}\log\Abs{\frac{\overline w_n+\varphi(+\infty)-1}{w_n-\varphi(+\infty)}} \\
        \geq2\lim_{n\to\infty}\frac{\Re\varphi(+\infty)-1/2}{(\Re w_n+\Re\varphi(+\infty)-1)^2}
        =\frac{2}{\alpha},
    \end{multline*}
    and so $\norm{\sC_\varphi}_\e^2=2/\alpha$. 
    
    For the converse, suppose that $\norm{\sC_\varphi}_\e^2=2/\alpha$. Fix a sequence $\{w_n\}_{n\in\bZ^+}$ in $\bC_{1/2}$ with $\Re w_n\to1/2$ as $n\to\infty$ and with
    $$\norm{\sC_\varphi}_\e^2=\lim_{n\to\infty}\frac{\sM(\varphi,w_n)}{\Re w_n-1/2}.$$
    By \cref{eq:mean-counting-estimate}, since $\norm{\sC_\varphi}_\e^2=2/\alpha$, it is necessarily the case that
    $$w_n\to\frac{1}{2}+i\Im\varphi(+\infty)$$
    as $n\to\infty$. By the proof of \cite{brevig_mean_2021}*{Theorem 1.2}, we can write
    $$\sM(\varphi,w)=\log\Abs{\frac{\overline w+\varphi(+\infty)-1}{w-\varphi(+\infty)}}+\lim_{\sigma\downarrow0}\int_{\bT^\infty}\log\abs{(\Phi_w)_\chi(\sigma)}\,\dd m_\infty(\chi)$$
    with
    $$\Phi_w(s)=\frac{w-\varphi(s)}{\overline w+\varphi(s)-1}.$$
    Taking $w=w_n$, dividing by $\Re w_n-1/2$ and letting $n\to\infty$, we find that
    $$\lim_{n\to\infty}\lim_{\sigma\downarrow0}\int_{\bT^\infty}\frac{\log\abs{(\Phi_{w_n})_\chi(\sigma)}}{\Re w_n-1/2}\,\dd m_\infty(\chi)=0.$$
    Since $\abs{(\Phi_{w_n})_\chi(\sigma)}\leq1$ for almost every $\chi\in\mathbb T^\infty$ and all $\sigma>0$, two applications of Fatou's lemma yield that
    \begin{equation}\label{eq:liminf}
    \liminf_{n\to\infty}\frac{-\log\abs{\Phi_{w_n}^*(\chi)}}{\Re w_n-1/2}=0
    \end{equation}
    for almost every $\chi\in\bT^\infty$. Supposing for a contradiction that $\Re\varphi^*(\chi)>1/2$ for a set of $\chi\in\bT^\infty$ of positive measure, we can find a $\chi\in\bT^\infty$ such that both this and \cref{eq:liminf} hold. Using \cite{brevig_mean_2021}*{Lemma 2.3}, we can then estimate
    \begin{multline*}
    0=\liminf_{n\to\infty}\frac{-\log\abs{\Phi_{w_n}^*(\chi)}}{\Re w_n-1/2}\geq\lim_{n\to\infty}\frac{2(\Re\varphi^*(\chi)-1/2)}{\abs{\overline w_n+\varphi^*(\chi)-1}^2}\\=\frac{2(\Re\varphi^*(\chi)-1/2)}{\abs{\varphi^*(\chi)-i\Im\varphi(+\infty)-1/2}^2}>0,
    \end{multline*}
    a contradiction. The result follows.
\end{proof}

\subsection*{Acknowledgments} I would like to thank my PhD supervisor, Ole Fredrik Brevig, for his insightful comments and suggestions that helped improve the paper.

\subsection*{AI Declaration}
During the preparation of this manuscript, the author used OpenAI's GPT-6.2 Sol as a tool for literature search, proofreading, and performing simple computations. The author also used GPT-6.2 Astra to find an initial proof of \cref{lemma:limsup-bound-by-one}. This proof worked by approximating $f\in\sH^2$ by a function $F$ the same way as Konyagin and Queffélec \cite{konyagin_translation_2001}*{proof of Theorem 2.1(a)}, then computing the Fourier transform of $t\mapsto F'(1/2+\sigma+it)$ and using Plancherel's theorem directly on this. The author suggested that this could be done in an easier way using the Schur test, which led to the first version of the current proof. This was subsequently rewritten and simplified by the author. All other proofs and arguments are entirely the author's own. The manuscript is entirely written by the author, and the author takes full responsibility for its content.

\bibliography{references}

\end{document}